\documentclass[11pt,a4paper]{amsart}
\usepackage{amsmath,amssymb}
\usepackage{a4wide}
\usepackage[textwidth=150mm,textheight=230mm,hcentering,
            marginparwidth=23mm,marginparsep=5mm]{geometry}
\usepackage{caption}
\usepackage[dvipsnames,table]{xcolor}
\usepackage{tikz,booktabs,array}
\usepackage[hidelinks]{hyperref}

\usepackage[hang,flushmargin]{footmisc}

\newtheorem{conjecture}{Conjecture}
\newtheorem{proposition}{Proposition}
\newtheorem{question}{Question}
\DeclareMathOperator{\dinv}{dinv}

\newcommand{\JJ}{\mathcal J}
\newcommand{\DD}{\mathcal D}
\newcommand{\NE}{\mathsf{NE}}
\newcommand{\NN}{\mathsf N}
\newcommand{\EE}{\mathsf E}

\newcommand{\dyckpicture}[2][6]{%
\begin{tikzpicture}[x=5mm,y=5mm,baseline=(current bounding box.center)]
 \draw[step=1,gray!25,very thin] (0,0) grid (#1,#1);
 \draw[gray!65,dashed] (0,0)--(#1,#1);
 \coordinate (pos) at (0,0);
 \foreach \step in {#2}{%
   \if\step N\draw[MidnightBlue,line width=1.1pt]
     (pos)--++(0,1) coordinate (pos);%
   \else\draw[MidnightBlue,line width=1.1pt]
     (pos)--++(1,0) coordinate (pos);\fi
 }
\end{tikzpicture}}
\newcommand{\pointpicture}[2][2.5]{%
\begin{tikzpicture}[x=7mm,y=7mm,baseline=(current bounding box.center)]
 \draw[step=1,gray!25,very thin] (0,0) grid (5,#1);
 \foreach \xx/\yy in {#2}{%
  \fill[MidnightBlue] (\xx,\yy) circle (2.2pt);
  \node[above right,inner sep=1pt,font=\scriptsize] at (\xx,\yy) {$\xx,\yy$};
 }
\end{tikzpicture}}
\newcommand{\examplepictures}[3][2.5]{%
\begin{center}
\begin{minipage}{\linewidth}
\captionsetup{type=figure}
\centering
\begin{tabular}{@{}c@{\qquad}c@{}}
\dyckpicture{#2}&\pointpicture[#1]{#3}
\end{tabular}
\caption{The path $P$ and its diagram $X(P)$. The two blocks
$(3,3,4)$ and $(6,6,6)$ give rows one and zero, respectively.}
\label{fig:P}
\end{minipage}
\end{center}}

\title[A proposed involution exchanging area and bounce]{A proposed involution
exchanging area and bounce on Dyck paths}
\author[Einar Steingr\'imsson]{Einar Steingr\'imsson$^{*\dagger}$\\
  {\small\NoCaseChange{Department of Mathematics and Statistics,
    University of Strathclyde}}}
\thanks{$^{*}$The construction presented here grew out of extensive mathematical
discussions between the author and OpenAI's ChatGPT, which also assisted
in writing this paper.}
\thanks{\noindent$^{\dagger}$%
\href{mailto:einar@alum.mit.edu}{einar@alum.mit.edu}}
\date{}

\begin{document}
\begin{abstract}
  We describe a proposed involution on Dyck paths exchanging area and bounce.
  To a path $P$ of semilength $n$, with area $A$ and bounce $B$, we assign a
  partition $\lambda(P)$ of $\binom n2-A-B$. Our procedure uses each partition
  at most once for given $n,A,B$, so that for fixed $n$ the triple
  $(A,B,\lambda(P))$ determines $P$ whenever the procedure succeeds.  We
  conjecture that it always succeeds and that interchanging $A$ and $B$ gives
  the same set of partitions.

  If the conjecture holds, matching paths with the same partition gives the
  desired involution and hence a bijective proof of the symmetry of the
  $(q,t)$-Catalan numbers.  We have verified the conjecture for all $n\le14$.
  For $n=15$ we bypassed the labeling procedure in two cases, pairing singleton
  classes directly and mapping every path with $A=B$ to itself. We verified
  that the resulting map is an involution exchanging area and bounce.
  A proposed proof of the conjecture will be presented in a companion paper.

  We also pose questions about possible simplifications of the procedure for
  assigning partitions to paths. In particular, can $\lambda(P)$ be determined
  directly from $P$, without considering any other path?
\end{abstract}
\maketitle
\thispagestyle{empty}

\section{The proposed involution}

Let $\DD_n$ be the set of Dyck paths of semilength $n$.
Garsia and Haiman~\cite{GH} introduced the $q,t$-Catalan polynomial
$C_n(q,t)$ by giving an expression for it as a rational function
of $q$ and $t$. The symmetry $C_n(q,t)=C_n(t,q)$ follows from
their formula. Haglund~\cite{Hag} introduced the bounce statistic
and conjectured, and Garsia and Haglund~\cite{GHproof} proved, that
$$
 C_n(q,t)=\sum_{P\in\DD_n}q^{A(P)}t^{B(P)},
$$
where $A(P)$ and $B(P)$ are the area and bounce of $P$, respectively.
Finding a bijection on $\DD_n$ exchanging these two statistics has
long been a problem of interest.

An equivalent problem is to find a bijection exchanging area and
the number of diagonal inversions, denoted by $\dinv$. To see this,
let $a_i$ be the number of complete unit squares between $P$ and
the diagonal in the row containing the $i$th north step of $P$,
counting from the bottom. Then
$$
 A(P)=\sum_{i=1}^n a_i,\qquad
 \dinv(P)=\#\{(i,j):1\le i<j\le n,\ a_i-a_j\in\{0,1\}\}.
$$
Let $Z$ be the zeta map of~\cite[Theorem 3.15]{Hagbook} followed
by reflection in the line $x+y=n$ and reversal of the direction
in which the path is traversed. The reason for the reflection and
reversal is explained in Section~\ref{sec:heights}. The map $Z$
is a bijection on $\DD_n$ satisfying
$$
 (A(Z(P)),B(Z(P)))=(\dinv(P),A(P)).
$$
Thus, if $\phi$ exchanges area and bounce, then $Z^{-1}\phi Z$
exchanges area and $\dinv$. Conversely, if $\psi$ exchanges area
and $\dinv$, then $Z\psi Z^{-1}$ exchanges area and bounce.
In either direction an involution gives an involution.

Recent preprints give solutions for area and $\dinv$. Hawkes~\cite{Hawkes}
constructs an involution using archives, which are ordered lists of records
satisfying certain compatibility conditions.  Baek, Hwang, La and
Yang~\cite{BHLY} construct a bijection using two sign-reversing involutions on
labeled terms of the Garsia--Haiman formula. Their bijection need not be an
involution.  They also describe how to obtain one from it \cite[Remark
6.4]{BHLY}.  Gurung, Lee, Li and Loehr~\cite[Theorems~B and~8.8]{GLLL}
use pairs of opposite chains of partitions to construct an
involution exchanging area and $\dinv$. They show that the
chains can be chosen so that the image of a path can be
computed in time polynomial in its semilength.

Suppose we are given a Dyck path $P$ of semilength $n$, with area $A$ and bounce
$B$. We wish to find a path with area $B$ and bounce $A$, such that applying the
same rule to the new path takes us back to $P$.

Let $\DD_n(A,B)$ be the set of paths of semilength $n$ with area
$A$ and bounce $B$, and let
$$
 d=\binom n2-A-B.
$$
We first associate to $P$ a set $\JJ(P)$ of partitions of $d$.
Working through the paths in $\DD_n(A,B)$ in a specified order,
we use symmetric differences of these sets to assign a single
partition $\lambda(P)$ to each path. We call this partition the
\emph{label} of $P$. We assign a partition only if it has not
already been assigned to an earlier path in the same class.
Thus, whenever the procedure succeeds, the triple $(A,B,\lambda(P))$
determines $P$ for fixed $n$.

We conjecture that the procedure always succeeds and that the
partitions assigned to the paths in $\DD_n(A,B)$ are precisely
those assigned to the paths in $\DD_n(B,A)$. We then match each
path in the first class with the path in the second class having
the same label. We give two worked examples in Section~\ref{sec:examples}
and discuss the work involved in Section~\ref{sec:work}.

\subsection{The heights and the bounce contacts}\label{sec:heights}

A Dyck path of positive semilength $n$ starts at $(0,0)$, ends at $(n,n)$,
consists of $n$ north steps $\NN$ and $n$ east steps $\EE$, and stays weakly
above the diagonal $y=x$.

Number its east steps $1,\ldots,n$ in the order in which they occur. Let $e_j$
be the vertical coordinate, or \emph{height}, of the $j$th east step. Then
$$
 1\le e_1\le\cdots\le e_n=n,\qquad e_j\ge j.
$$
The sequence $(e_1,\ldots,e_n)$ determines the path. To reconstruct it,
go north to height $e_1$, take an east step, go north to height $e_2$,
take an east step, and continue. If $e_{j+1}=e_j$, no north step is
taken between the $j$th and $(j+1)$st east steps.

The \emph{area} $A(P)$ of a path $P$ is defined to be
$$
 A(P)=\sum_{j=1}^n(e_j-j).
$$

Indeed, in column $j$ there are $e_j-j$ complete unit squares between the path
and the diagonal. In addition there is one half square in each column,
so the geometric area between the path and the diagonal is $A(P)+n/2$.

For \emph{bounce}, start at $(n,n)$, move west until reaching the top of a
north step of $P$, then move south to the diagonal, and repeat. Let
$$
 n=q_0>q_1>\cdots>q_k=0
$$
be the coordinates of the successive diagonal contacts. The initial contact
$n$ and final contact $0$ are included. The contacts can be computed directly
from the heights by
$$
 q_{i+1}=\#\{j:e_j<q_i\}.
$$
In fact, the top of the $q_i$th north step has as its
$x$-coordinate the number of east steps taken at heights less than
$q_i$. Thus each iteration gives the next contact. Since $e_j\ge j$,
only the first $q_i-1$ heights can be less than $q_i$. Hence
$q_{i+1}<q_i$ for $0\le i<k$.

Following the convention in Haglund~\cite[Section 1]{HagSch}, we define
the \emph{bounce} of $P$ to be
$$
 B(P)=q_1+\cdots+q_{k-1}.
$$
His original definition~\cite[Section 1]{Hag} is in terms of words. With north
steps denoted by $0$ and east steps by $1$, a final run of $s$ ones gives the
first contact $n-s$.  Moving the last $s$ zeros next to the final $s$ ones and
deleting the resulting $0^s1^s$ leaves the first $n-s$ north steps in their
original positions and completes the shorter path with east steps. Iterating
gives precisely the same contacts.  The descents of the resulting balanced word
occur precisely at positions $2q_i$, for $1\le i<k$. Thus Haglund's statistic,
which is half the major index of this word, is $B(P)$.

In the convention of \cite[Definition 3.1]{Hagbook} one starts
at $(0,0)$ and moves north until reaching the left endpoint of an
east step of $P$, then east to the diagonal, and repeats until
reaching $(n,n)$. Each interior contact $(j,j)$ contributes $n-j$.
To pass from our convention to that one, reflect the path in
$x+y=n$ and traverse the reflected path
in reverse. This preserves area and takes a contact $(q_i,q_i)$
to $(n-q_i,n-q_i)$. The two prescriptions need not give the same
answer on the same path. For example, $\mathsf{NNEENE}$ has
bounce $2$ by our convention and $1$ by the other. Thus when
using the zeta map as in \cite[Chapter 3]{Hagbook}, we follow
it by this reflection and reversal.

\subsection{The points associated with a path}\label{sec:points}

We associate to $P$ a \emph{diagram} $X(P)$ of $n$ points, one for
each east step. Figures~\ref{fig:P} and~\ref{fig:Q} show two paths
of semilength six together with their diagrams.

Cut the height sequence at the indices $q_1,\ldots,q_{k-1}$.
Number the resulting blocks from \emph{right to left}, starting
at $0$. Block $i$ has length $h_i=q_i-q_{i+1}$ and consists of
the heights $e_{q_{i+1}+1},\ldots,e_{q_i}$. Subtract $q_i$ from
each of them and add $0,1,\ldots,h_i-1$, respectively. These are
the $x$-coordinates of the points in \emph{row} $i$. In other
words, the $r$th point from the left in this row is
$$
 (x,y)=\bigl(e_{q_{i+1}+r}-q_i+r-1,\ i\bigr),\qquad 1\le r\le h_i.
$$
The $x$-coordinates sum to $A$, since their sum in block $i$ is
$\sum_{j=q_{i+1}+1}^{q_i}(e_j-j)$. The $y$-coordinates sum to
$\sum_i i h_i=\sum_{i=1}^{k-1}q_i=B$.

For finding the other paths in a class it is convenient to work
backwards. Let $X_i$ be the set of $x$-coordinates in row $i$.
The possible diagrams are obtained by taking positive row lengths
$h_0,\ldots,h_{k-1}$ of sum $n$ and choosing sets of sizes $h_i$
satisfying
\begin{equation}\label{eq:allowed}
 X_0=\{0,\ldots,h_0-1\},\qquad
 X_i\subseteq\{0,\ldots,h_{i-1}+h_i-2\}\quad(i>0).
\end{equation}

Indeed, all heights in block zero equal $n$, and those in
block $i>0$ lie between $q_i$ and $q_{i-1}-1$. Conversely, let
$q_i=\sum_{j\ge i}h_j$. If the elements of $X_i$ in increasing
order are $x_1,\ldots,x_{h_i}$, the heights in this block are
$q_i+x_r-r+1$ for $1\le r\le h_i$. These increase weakly since
the $x_r$ increase strictly. For $i>0$ we have
$$
 r-1\le x_r\le h_{i-1}+r-2,
$$
since there must be room in the interval in \eqref{eq:allowed}
for $r-1$ elements below $x_r$ and $h_i-r$ above it. Hence
$$
 q_i\le q_i+x_r-r+1\le q_{i-1}-1.
$$
Reading the blocks from row $k-1$ down
to row zero gives the path. Indeed, each height in block $i$ is
at least $q_i$, hence at least its position, and exactly $q_{i+1}$
heights are less than $q_i$. This recovers the prescribed contacts.
Thus to list $\DD_n(A,B)$ we need
only take the row lengths with $\sum_i i h_i=B$ and the row sets
whose elements have total sum $A$.

\subsection{A set of partitions associated with a path}

Assign the slots $0,1,\ldots,n-1$ bijectively to the $n$ points.
A point $(x,y)$ has \emph{starting slot} $p=x+y$ and must receive
a slot $s\ge p$. Its \emph{jump} is $t=s-p$. For each point
choose an \emph{ordered list} of exactly $y$ nonnegative integers
of sum $t$. In row zero the list is empty, so a point $(x,0)$
must receive slot $x$.

There is always at least one such assignment. Read the rows in
order $0,1,\ldots,k-1$, each from left to right, and give the
points the slots in increasing order. For $i>0$ the $r$th point
of row $i$ has $x_r\le h_{i-1}+r-2$ by \eqref{eq:allowed}, so
$$
 x_r+i\le h_{i-1}+r+i-2\le h_0+\cdots+h_{i-1}+r-1,
$$
where the last expression is its assigned slot. The second inequality
holds because the $i-1$ rows preceding row $i-1$ are all nonempty.

Collect the positive entries of all the lists and arrange them
in weakly decreasing order. This gives a partition of $d$, since
$$
 \sum t=\sum_{s=0}^{n-1}s-\sum_{(x,y)\in X(P)}(x+y)
       =\binom n2-A-B.
$$
In particular, the existence of such an assignment shows that $d\ge0$.
We abbreviate $(2,1,1)$ to $211$, for instance. When $d=0$ the
empty partition is the only possibility. A set containing the
empty partition is different from the empty set.

Take all slot assignments and all choices of the ordered lists.
The \emph{parity set} $\JJ(P)$ consists of the partitions that
occur an odd number of times. For example, a jump of two in row
two gives the lists $(0,2),(1,1),(2,0)$. With the other choices
held fixed, the first and last give the same partition and cancel,
so only $(1,1)$ need be considered.

The existence of a slot assignment does not in itself show that
$\JJ(P)$ is nonempty, since every partition might occur an even
number of times. Even if $\JJ(P)$ is nonempty, we still have to
consider cancellations involving other paths, as we now explain.

\subsection{Assigning one partition to each path}\label{sec:elimination}

Work with one class $\DD_n(A,B)$ at a time. Start each class with
no labels assigned and no sets saved.

\emph{The path order.} First count the number of consecutive copies of $\NE$
at the \emph{end} of each path word. Paths with more such copies come first.
If two paths have the same count, compare their height sequences
lexicographically, with the smaller sequence first.

\emph{The partition order.} Write partitions as weakly decreasing lists of
parts and compare them lexicographically. For example, among partitions of $4$,
$$
 4>31>22>211>1111.
$$

Process the paths in the stated order. For a path $P$, start with the
\emph{current set} $S=\JJ(P)$.
\begin{enumerate}
\item If $S$ is empty, declare that the construction has failed for this class.
\item Otherwise, let $\mu$ be the largest partition in $S$.
\item If $\mu$ has not yet been used as a label in this class, assign
$\lambda(P)=\mu$ and \emph{save the current set} as $S_\mu=S$. Continue to the
next path.
\item If $\mu$ was previously used, replace $S$ by $S\triangle S_\mu$, where
the \emph{symmetric difference} $U\triangle V$ contains exactly the elements
belonging to one, but not both, of $U,V$. Return to step 1.
\end{enumerate}
The saved set $S_\mu$ is the set left \emph{after any earlier cancellations},
not necessarily the original $\JJ$ of the path labeled $\mu$. Each
cancellation removes the current largest partition and cannot introduce a
larger one, so this algorithm terminates after finitely many cancellations.

For example, suppose the first three parity sets in a class were
$\{4,31\}$, $\{4,22\}$ and $\{31\}$, in that order. We would save
$S_4=\{4,31\}$ and then $S_{31}=\{4,22\}\triangle S_4=\{31,22\}$.
For the third path we would thus obtain $\{31\}\triangle S_{31}=\{22\}$.

The use of symmetric differences can therefore give a path a label
that does not belong to its original set $\JJ(P)$. We shall see
this in Section~\ref{sec:seven}.

\begin{conjecture}\label{conj:rule}
The procedure never fails. For every $n,A,B$ the set of labels
assigned to $\DD_n(A,B)$ equals the set assigned to $\DD_n(B,A)$.
\end{conjecture}

A proposed proof of Conjecture~\ref{conj:rule} will be presented
in the companion paper~\cite{Proof}.

\subsection{The role of the path order}

For fixed $n$, let $V(A,B)$ be the vector space over $\mathbb F_2$
spanned by the characteristic vectors of the sets $\JJ(P)$ for
$P\in\DD_n(A,B)$. We identify a set with its characteristic vector,
so that addition is symmetric difference. The \emph{leading partition}
of a nonempty set is its largest partition in the order specified
above. With this terminology our procedure is Gaussian elimination.

\begin{proposition}\label{prop:order}
  The procedure succeeds on $\DD_n(A,B)$ if and only if the family of
  vectors $(\JJ(P))_{P\in\DD_n(A,B)}$ is linearly independent. When it succeeds,
  the labels assigned are precisely the leading partitions of the nonzero
  vectors in $V(A,B)$. In particular, whether the procedure succeeds is
  independent of the order of the paths, and when it succeeds, so is the
  set of labels.
\end{proposition}

\begin{proof}
The saved sets have distinct leading partitions. In a sum of one
or more distinct saved sets, the largest of their leading partitions
occurs in just one summand. It therefore survives and is the leading
partition of the sum.

As long as the procedure has not failed, the saved sets span the
same space as the parity sets of the paths processed so far. Indeed,
each new saved set is obtained from the corresponding parity set by
adding earlier saved sets, and adding those same sets again recovers
the parity set.

Now consider the next path $P$. If the current set becomes empty,
$\JJ(P)$ is a sum of earlier saved sets. Conversely, if $\JJ(P)$
belongs to their span, so does every current set obtained from it.
By the first paragraph, as long as this set is nonempty its leading
partition is a label already used. Thus the procedure must eventually
reach the empty set. This proves the first assertion.

If the procedure succeeds, the saved sets span $V(A,B)$. The first
paragraph now shows that the leading partitions of its nonzero
vectors are exactly the labels of the saved sets.
\end{proof}

Equivalently, Conjecture~\ref{conj:rule} asserts linear independence
in every class and equality of the sets of leading partitions of
$V(A,B)$ and $V(B,A)$. The spaces themselves can be different,
as we shall see in Section~\ref{sec:two}.

One advantage of our choice of path order is that we can delete
all terminal copies of $\NE$ before finding the label of a path.
Indeed, for a path $P$ of semilength $n$ we have
$$
 \lambda(P\NE)=\lambda(P)
$$
whenever the label on the right is assigned. For the empty path
this follows from the convention below, since $\NE$ receives the
empty partition.

We first show that $\JJ(P\NE)=\JJ(P)$ for $n>0$. The first
bounce contact after $n+1$ is $n$, and from there on the contacts
are those of $P$. Thus appending $\NE$ adds a new row zero
consisting of the origin and moves each old point $(x,y)$ to
$(x,y+1)$.

The new origin must take slot zero. Subtract one from all the
other slot numbers. The available slots are now $0,\ldots,n-1$,
and the starting slot of each old point is again $x+y$. The only
change is that the list at each old point now has one extra entry.

For each old point $(x,y)$ let $b$ be $x+y$ plus the sum of the
first $y$ entries of its list. If its last entry is $u$, its
assigned slot is $b+u$.

Suppose two points have the same $b$. Interchange their last
entries and their assigned slots. This gives another permissible
choice with the same partition, and it is different since the
slots are distinct. To make the pairing unambiguous, take the
first such pair in a fixed ordering of the pairs of points.
The values of $b$ do not change, so repeating the operation
returns us to the original choice. All these contributions
therefore cancel in pairs.

If the $n$ values of $b$ are distinct, they must be
$0,\ldots,n-1$, since each is nonnegative and at most its assigned
slot. Their sum is consequently the sum of the assigned slots.
Thus every last entry is zero. Deleting these zeros gives exactly
the choices for $P$, each once, proving $\JJ(P\NE)=\JJ(P)$.

Finally, if $P$ has area $A$ and bounce $B$, then $P\NE$ has
area $A$ and bounce $B+n$. The paths ending in $\NE$ come first
in $\DD_{n+1}(A,B+n)$. Deleting the last $\NE$ from each gives
all the paths in $\DD_n(A,B)$ in precisely their prescribed order.
Indeed, the number of terminal copies drops by one for each path
and the last height $n+1$ is deleted from every height sequence.
Thus the two calculations start with the same parity sets in the
same order, and all the cancellations agree.

\subsection{Matching the paths}

If the conjecture holds, let $\phi(P)$ be the unique path $Q$ of
the same semilength satisfying
$$
 (A(Q),B(Q),\lambda(Q))=(B(P),A(P),\lambda(P)).
$$
Indeed, no two paths in the same class receive the same label.
Applying the rule to $Q$ therefore gives back $P$, and every
path with equal area and bounce is mapped to itself. We assign
the empty partition to the empty path and map it to itself.

By Proposition~\ref{prop:order}, if the conjecture holds, any choice
of a path order in each class gives an involution. Both the label of an
individual path and its partner may depend on the orders chosen.
We illustrate this in Section~\ref{sec:seven}.

Given $n,A,B$ and a partition $\lambda$, we can recover the corresponding
path, if there is one, by listing the paths in $\DD_n(A,B)$ as described
in Section~\ref{sec:points} and processing them in the order specified in
Section~\ref{sec:elimination} until we first assign the label $\lambda$.
If we successfully label the entire class without using $\lambda$, there
is no such path.

To find $\phi(P)$ we need only process the first class up to and
including $P$. In the second class we can stop as soon as we
encounter the label $\lambda(P)$.

\section{Two worked examples}\label{sec:examples}

Whenever we list slots and jumps, we take the points in positive
rows in order of increasing row number, then increasing
$x$-coordinate. The points in row zero always occupy their
starting slots.

\subsection{Two paths of semilength six with
\texorpdfstring{$(A,B)=(7,3)$}{(A,B)=(7,3)}}\label{sec:two}

\subsubsection*{$P=\mathsf{NNNEENENNEEE}$}

\examplepictures{N,N,N,E,E,N,E,N,N,E,E,E}{0/0,1/0,2/0,0/1,1/1,3/1}

The east-step heights are $(3,3,4,6,6,6)$, the bounce contacts are $(6,3,0)$,
and
$$
 A=7,\qquad B=3,\qquad d=15-7-3=5.
$$
The blocks are $(3,3,4)\mid(6,6,6)$. They give row $0$ with $x=0,1,2$ and row
$1$ with $x=0,1,3$. Thus the six points are
$$
 (0,0),(1,0),(2,0),(0,1),(1,1),(3,1).
$$
The first three points occupy slots $0,1,2$. The other points start at slots
$1,2,4$ and must occupy $3,4,5$. All are in row $1$, so each positive jump
contributes one part. The admissible assignments are
$$
\begin{array}{c|c|c}
\text{slots for row-1 points}&\text{jumps}&\text{partition}\\\hline
(3,4,5)&(2,2,1)&221\\
(3,5,4)&(2,3,0)&32\\
(4,3,5)&(3,1,1)&311\\
(5,3,4)&(4,1,0)&41
\end{array}
$$
Each occurs once, so
$$
 {\JJ(P)=\{41,32,311,221\}.}
$$

\newpage
\subsubsection*{$Q=\mathsf{NENNENNNEEEE}$}

\begin{center}
\begin{minipage}{\linewidth}
\captionsetup{type=figure}
\centering
\begin{tabular}{@{}c@{\qquad}c@{}}
\begin{tikzpicture}[x=6.5mm,y=6.5mm,baseline=(current bounding box.center)]
 \draw[step=1,gray!25,very thin] (0,0) grid (6,6);
 \draw[gray!65,dashed] (0,0)--(6,6);
 \draw[MidnightBlue,line width=1.1pt]
   (0,0)--(0,1)--(1,1)--(1,3)--(2,3)--(2,6)--(6,6);
 \draw[BrickRed,line width=.8pt,densely dashed]
   (6,6)--(2,6)--(2,2)--(1,2)--(1,1)--(0,1)--(0,0);
 \foreach \xx/\yy in {6/6,2/2,1/1,0/0}{
   \fill[BrickRed] (\xx,\yy) circle (1.6pt);
   \node[below right,inner sep=2pt,font=\scriptsize]
      at (\xx,\yy) {$(\xx,\yy)$};
 }
\end{tikzpicture}&
\pointpicture{0/0,1/0,2/0,3/0,1/1,0/2}
\end{tabular}
\caption{The path $Q$ and its diagram $X(Q)$. The dashed red line
shows the bounce path, starting at $(6,6)$. Its two interior contacts
contribute $2+1$ to the bounce.}
\label{fig:Q}
\end{minipage}
\end{center}

The heights are $(1,3,6,6,6,6)$, the contacts are $(6,2,1,0)$, and again
$(A,B,d)=(7,3,5)$. The blocks are $(1)\mid(3)\mid(6,6,6,6)$. They give
$$
\begin{array}{c|c}y&x\text{-coordinates}\\\hline0&0,1,2,3\\1&1\\2&0\end{array}.
$$
The row-zero points occupy $0,1,2,3$. The row-one point $(1,1)$ and row-two
point $(0,2)$ both start at slot $2$ and must occupy $4,5$.

If the row-one point takes $4$, the jumps are $2,3$. The lists
for the point in row two are
$$
 (0,3),\quad(1,2),\quad(2,1),\quad(3,0).
$$
Their contributions cancel in pairs. If the row-one point takes
$5$, the jumps are $3,2$. The lists $(0,2)$, $(1,1)$ and $(2,0)$
for the row-two point leave only $11$ modulo two, giving $311$
after adjoining the row-one part $3$. Therefore
$$
 {\JJ(Q)=\{311\}.}
$$

These are all the paths in this class. In fact, the interior
contacts summing to $3$ are either $3$ alone or $2,1$. They give
row lengths $(3,3)$ or $(4,1,1)$, respectively. In both cases
the least possible area is $6$. To obtain area $7$ we must
increase the last $x$-coordinate in row one by $1$, since in the
second case the only point of row two has $x=0$ by \eqref{eq:allowed}.

Neither path ends in $\NE$. The height sequence of $Q$ comes first
lexicographically, so we process $Q$ first. It receives label $311$. Then $P$
receives the unused largest partition $41$. Thus
$$
 {\lambda(\mathsf{NNNEENENNEEE})=41,\qquad
 \lambda(\mathsf{NENNENNNEEEE})=311.}
$$

\subsubsection*{The image class, with $A=3$, $B=7$, and $d=5$}

We now apply exactly the same construction to the paths with area $3$ and
bounce $7$. Their labels will tell us which is the image of $P$ and which is
the image of $Q$.

The possible sets of interior bounce contacts with sum $7$ are $\{1,2,4\}$,
$\{2,5\}$, and $\{3,4\}$. For a fixed contact sequence, the smallest possible
entries of block $i$ are all $q_i$. For $i>0$ the entries can be increased up
to $q_{i-1}-1$, provided they remain weakly increasing. This follows from the
contact recursion. The sum of the heights must be $1+2+\cdots+6+A=21+A=24$.

The minimum height sequences for the three sets of contacts are respectively
$(1,2,4,4,6,6)$, $(2,2,5,5,5,6)$, and $(3,3,3,4,6,6)$. Their sums are
$23,25,25$. Only the first sequence can give sum $24$. Increasing its second
or fourth entry by $1$ gives precisely the two paths below.

Let $P'$ and $Q'$ denote the paths with heights $(1,3,4,4,6,6)$
and $(1,2,4,5,6,6)$, respectively. Cutting at the contacts gives
$$
 \begin{array}{c|c|c}
   &\text{blocks in order }3,2,1,0&(X_0,X_1,X_2,X_3)\\ \hline
 P'&(1)\mid(3)\mid(4,4)\mid(6,6)&(01,01,1,0)\\
 Q'&(1)\mid(2)\mid(4,5)\mid(6,6)&(01,02,0,0)
 \end{array}
$$
Here $02$ denotes the set $\{0,2\}$, and likewise for the other
row sets. The four points in positive rows have row numbers
$1,1,2,3$. Their starting slots are $1,2,3,3$ for $P'$ and
$1,3,2,3$ for $Q'$. They must occupy slots $2,3,4,5$.

For a point in row two, each list $(a,b)$ with $a\ne b$ cancels with $(b,a)$,
since the two lists give the same partition. Thus only a list with equal entries
can survive, so the jump must be even.  For a point in row three a jump of one
gives the part $1$ in three ways. A jump of two gives $2$ in three ways and $11$
in three ways. For each of $P'$ and $Q'$ there are twelve permissible slot
assignments, of which eight survive these local cancellations. They are
$$
 \begin{array}{c|c|c|l}
 &\text{slots}&\text{jumps}&\text{partitions}\\ \hline
 P'&(2,3,5,4)&(1,1,2,1)&11111\\
   &(2,4,3,5)&(1,2,0,2)&221,2111\\
   &(2,4,5,3)&(1,2,2,0)&2111\\
   &(2,5,3,4)&(1,3,0,1)&311\\
   &(3,2,5,4)&(2,0,2,1)&2111\\
   &(4,2,3,5)&(3,0,0,2)&32,311\\
   &(4,2,5,3)&(3,0,2,0)&311\\
   &(5,2,3,4)&(4,0,0,1)&41\\ \hline
 Q'&(2,3,4,5)&(1,0,2,2)&2111,11111\\
   &(2,5,4,3)&(1,2,2,0)&2111\\
   &(3,4,2,5)&(2,1,0,2)&221,2111\\
   &(3,5,2,4)&(2,2,0,1)&221\\
   &(4,3,2,5)&(3,0,0,2)&32,311\\
   &(4,5,2,3)&(3,2,0,0)&32\\
   &(5,3,2,4)&(4,0,0,1)&41\\
   &(5,4,2,3)&(4,1,0,0)&41
 \end{array}
$$
For example, in the displayed table for $Q'$ the two occurrences
of $41$ cancel and the three occurrences of $2111$ leave one.

Neither path ends in $\NE$. The height sequence of $Q'$ is lexicographically
smaller than that of $P'$, so the processing order is
$$
\begin{array}{c|l|l|c}
&\text{path}&\JJ&\lambda\\\hline
1&\mathsf{NENENNENENEE}&\{311,2111,11111\}&311\\
2&\mathsf{NENNENEENNEE}&\{41,32,311,221,2111,11111\}&41
\end{array}
$$
The largest partitions are distinct, so no cancellation between paths is
needed. The labels agree with those of $Q$ and $P$, respectively. Thus the two
pairs of paths are
$$
{\begin{array}{rcl}
\mathsf{NNNEENENNEEE}&\longleftrightarrow&\mathsf{NENNENEENNEE}\quad (41)\\
\mathsf{NENNENNNEEEE}&\longleftrightarrow&\mathsf{NENENNENENEE}\quad (311).
\end{array}}
$$
In particular, the raw parity sets of the two paths with label $311$ are
different, even though the assigned labels are equal.

In fact, $V(7,3)\ne V(3,7)$. We have $\{311\}=\JJ(Q)\in V(7,3)$.
On the other hand, both $\JJ(P')$ and $\JJ(Q')$ contain both $311$
and $11111$. Thus every vector in $V(3,7)$ contains either both
of these partitions or neither, so $\{311\}\notin V(3,7)$.

\subsection{An example of semilength seven}\label{sec:seven}

The classes with $(A,B)=(17,2)$ and $(2,17)$ each have two paths.
The point sets are given in Table~\ref{tab:seven}, and the paths
are shown in Figure~\ref{fig:seven}. Here $d=2$.

For bounce two there can only be two rows, of sizes five and two.
Equation~\eqref{eq:allowed} forces the $x$-coordinates $0,\ldots,4$
in row zero, leaving two distinct $x$-coordinates of sum seven in $[0,5]$
for row one. Thus the two possible sets of $x$-coordinates are
$\{2,5\}$ and $\{3,4\}$.
For area two we can also find all the diagrams using
\eqref{eq:allowed}. Either there is one point of $x$-coordinate two
or there are two of $x$-coordinate one. A row of size at least three
would contribute at least three to the area. A point of $x$-coordinate
two in a singleton row needs a preceding row of size at least
three, which is impossible. If it is in a double row, the
preceding row must also have size at least two, contributing
at least one more to the area. Thus exactly two points have
$x$-coordinate one. A singleton row containing such a point must
immediately follow a double row by \eqref{eq:allowed}. Two such
singleton rows would require two distinct double rows, giving
area at least four. Hence the two points are either in two double
rows or in a double row followed by a singleton of $x$-coordinate
one. In the first case there are five
rows, and the two row numbers of the double rows must sum to
$17-(0+1+2+3+4)=7$, giving $3,4$. In the second case there are six
rows. The row number of the double row is $17-(0+\cdots+5)=2$,
and the singleton with $x$-coordinate one is in row three. This gives
precisely the two diagrams in the lower part of the table.

\begin{table}[htbp]
\centering\small
\begin{tabular}{@{}c l l l c@{}}
\toprule
&\text{Heights}&$(X_0,X_1,\ldots)$&$\JJ$&$\lambda$\\
\midrule
$P$&$(4,6,7,7,7,7,7)$&$(01234,25)$&$\{2\}$&$2$\\
$Q$&$(5,5,7,7,7,7,7)$&$(01234,34)$&$\{2,11\}$&$11$\\
\midrule
$P'$&$(2,2,4,4,5,6,7)$&$(0,0,0,01,01)$&$\{2,11\}$&$2$\\
$Q'$&$(1,2,4,5,5,6,7)$&$(0,0,01,1,0,0)$&$\{2\}$&$11$\\
\bottomrule
\end{tabular}
\caption{The two classes $(17,2)$ and $(2,17)$ at semilength seven,
each in processing order. In the point sets, $01234$ denotes the
set $\{0,1,2,3,4\}$, and likewise for the other sets.}
\label{tab:seven}
\end{table}

For $P$ the two points in row one, starting at slots $3,6$, must take slots
$5,6$, giving jumps $2,0$. For $Q$, with starting slots $4,5$, there are two
permissible assignments, $(5,6)$ and $(6,5)$, giving jumps $1,1$ and $2,0$,
respectively.  For both $P'$ and $Q'$ the starting slots in the positive rows
are $(1,2,3,4,4,5)$, but the row numbers differ. Those for $P'$ are
$1,2,3,3,4,4$ whereas for $Q'$ they are $1,2,2,3,4,5$.  A jump of one in row $y$
gives $1$ in $y$ ways. A jump of two gives $2$ in $y$ ways and $11$ in
$\binom y2$ ways. Since $d=2$, these counts suffice.  Slots $1,2,3$ are forced,
successively. Slot $4$ must then be assigned to one of the two points starting
at $4$, leaving two ways to assign slots $5,6$. Thus there are just four
permissible assignments.

For example, giving the points the slots in increasing order, as
in our proof that a permissible assignment exists, gives jumps $(0,0,0,0,1,1)$
for both $P'$ and $Q'$. The fifth point is in row four, so its
jump of one gives the part $1$ in four ways. Thus this assignment
contributes nothing to either parity set. The assignments that
remain after cancellation within each point's lists are as follows.
$$
\begin{array}{clll}
\toprule
\text{path}&\text{slots}&\text{jumps}&\text{partitions}\\
\midrule
P'&(1,2,3,6,4,5)&(0,0,0,2,0,0)&2,11\\
Q'&(1,2,3,5,4,6)&(0,0,0,1,0,1)&11\\
  &(1,2,3,6,4,5)&(0,0,0,2,0,0)&2,11\\
\bottomrule
\end{array}
$$
In this table the partition $11$ occurs twice for $Q'$ and cancels, leaving
$\JJ(Q')=\{2\}$. Notice that $P'$ ends in three consecutive copies
of $\NE$, whereas $Q'$ ends in two. Hence $P'$ is processed first,
even though its height sequence is lexicographically larger.
Its label is $2$ and the saved set for $2$ is $\{2,11\}$. For $Q'$
we take the symmetric difference
$$
 \{2\}\triangle\{2,11\}=\{11\}.
$$
This gives $\lambda(Q')=11$, a partition that does not belong to
$\JJ(Q')$. In the first class we process $P$ before $Q$ and obtain
$\{2,11\}\triangle\{2\}=\{11\}$ for $Q$. Thus $\phi(P)=P'$ and
$\phi(Q)=Q'$.

\begin{center}
\begin{minipage}{\linewidth}
\captionsetup{type=figure}
\centering
\begin{tabular}{@{}c@{\quad}c@{\quad}c@{}}
\dyckpicture[7]{N,N,N,N,E,N,N,E,N,E,E,E,E,E}&
$\longleftrightarrow$&
\dyckpicture[7]{N,N,E,E,N,N,E,E,N,E,N,E,N,E}\\
$P$&$\lambda(P)=\lambda(P')=(2)$&$P'$\\[2ex]
\dyckpicture[7]{N,N,N,N,N,E,E,N,N,E,E,E,E,E}&
$\longleftrightarrow$&
\dyckpicture[7]{N,E,N,E,N,N,E,N,E,E,N,E,N,E}\\
$Q$&$\lambda(Q)=\lambda(Q')=(1,1)$&$Q'$
\end{tabular}
\caption{The paths in Table~\ref{tab:seven}, paired by their
partition labels.}
\label{fig:seven}
\end{minipage}
\end{center}

Suppose we change the order in the second class only, processing
$Q'$ before $P'$. Then $Q'$ receives the label $2$ and $P'$ receives
the label $11$, since $\{2,11\}\triangle\{2\}=\{11\}$. The set of
labels is unchanged, but now $P$ is paired with $Q'$ and $Q$ with $P'$.

There are thus many ways of defining an involution by this procedure,
assuming Conjecture~\ref{conj:rule}. To see how much difference the
choice of path order can make, suppose
we order the paths in every class lexicographically by their heights,
without giving priority to paths ending in more copies of $\NE$.
For $n=12$ this changes the image of $105{,}336$ of the $208{,}012$
paths, and for $n=13$ it changes the image of $439{,}224$ of the
$742{,}900$ paths.

\begin{question}
For given $n$, how many distinct involutions can we obtain by varying
the order of the paths in each class while keeping the order of the
partitions fixed?
\end{question}

\begin{question}
For the path order specified in Section~\ref{sec:elimination}, can
one determine the partition $\lambda(P)$ directly from $P$,
without considering any other path in its $(A,B)$-class?
\end{question}

\begin{question}
Is there a choice of path order for which it is particularly easy
to determine $\lambda(P)$ directly from $P$? Can one choose the order
so that it is also easy to recover $P$ directly from $n,A,B$ and
$\lambda(P)$?
\end{question}

\section{Computing the involution}\label{sec:work}

How much work is involved in finding the image of a single path
by hand? Assume that Conjecture~\ref{conj:rule} holds. If $A=B$,
the path is its own image. If $\DD_n(A,B)$
contains just one path, we need only find the unique path in
$\DD_n(B,A)$. In all other cases the size of the class gives us
an upper bound on the number of paths we have to label in each
class. The work involved in finding $\JJ(P)$, however, can vary
considerably from one path to another.

Table~\ref{tab:work} gives some indication of the work involved for
$n=6$ and $7$. Omitting the two cases just mentioned leaves $86$
paths for $n=6$ and $350$ for $n=7$. For each of these paths $P$
we start afresh, processing the first class up
to and including $P$ and the second up to and including $\phi(P)$.
The counts include the work in both classes but exclude the work
of listing the paths in the classes.

For each slot assignment we first cancel, at each point separately,
pairs of ordered lists giving the same partition. An assignment
survives if at least one choice remains at every point. We count
one term for every way of choosing one of the remaining partitions
at each point, before canceling equal partitions obtained on combining
the parts. Thus, for example, the first assignment for $Q'$ in
Section~\ref{sec:two} gives two terms, $2111$ and $11111$. The last
line of the table counts only the symmetric differences used in
assigning labels.

\begin{center}
\begin{minipage}{\linewidth}
\captionsetup{type=table}
\centering
\begin{tabular}{@{}lrrrr@{}}
\toprule
 &\multicolumn{2}{c}{$n=6$}&\multicolumn{2}{c}{$n=7$}\\
\cmidrule(lr){2-3}\cmidrule(lr){4-5}
 &Median&Maximum&Median&Maximum\\
\midrule
Paths to be labeled             & 4& 6& 5& 15\\
Slot assignments                &22&48&78&378\\
Surviving assignments           &10&30&34&166\\
Terms after local cancellation  &12&33&49&204\\
Symmetric differences           & 0& 3& 2& 22\\
\bottomrule
\end{tabular}
\caption{Work involved in finding one image when $A\ne B$ and
$|\DD_n(A,B)|>1$. Each maximum is taken separately.}
\label{tab:work}
\end{minipage}
\end{center}

Using a Python program we checked the construction for all Dyck paths
of semilength at most $14$. We computed the area and bounce of each
path from its heights and grouped the paths accordingly. We carried
out the full labeling procedure even for singleton classes and classes
with $A=B$. For each path we checked that it received a partition of the
required sum and that no other path in its class received the same
partition. We also checked that $\DD_n(A,B)$ and $\DD_n(B,A)$ received
the same set of partitions. Thus matching equal labels paired each
path of area $A$ and bounce $B$ with a path of area $B$ and bounce $A$.

For $n=14$ and $15$ we computed the images of all paths using a
second program, written in C++. This program used the two shortcuts
described at the beginning of this section. Thus it assigned no labels
in singleton classes or in classes with $A=B$. In all other classes
it assigned distinct labels and checked that the two classes to be
matched received the same set of labels.

For $n=14$ the two programs agreed on the image of every one of the
$2{,}674{,}440$ paths. Each path occurred exactly once as a first
component in the output of the C++ program, and interchanging the
components of every pair gave the same list after sorting.

For $n=15$ a separate program read the pairs
$(P,\phi(P))$ from the output file and computed the area and bounce
of both paths in each pair from their step sequences. It verified
that each of the $9{,}694{,}845$ Dyck paths occurred exactly once as
a first component, that area and bounce were interchanged and that
$\phi(\phi(P))=P$ for every $P$. The $160{,}719$ paths mapped to
themselves were precisely those with equal area and bounce.

For $n=14$ computing the images and writing the pairs to a file took
about $64$ minutes on a laptop with an Intel Core i7-10710U processor
and $32$ GB of memory, using ten workers.

Bj\"orn Ragnar Bj\"ornsson ran the same C++ program for $n=14$ and
$15$ on a computer with an
AMD Ryzen 7 9700X processor (eight cores and sixteen hardware threads)
and $128$ GB of memory. He compiled the program with \texttt{g++ 15.3.1}
and used ten workers for both runs. Computing the images and writing
the pairs to a file took $10$ minutes and $47$ seconds for $n=14$
and about $5$ hours and $40$ minutes for $n=15$. Near the end of
the two runs the program occupied approximately $20$ GB and $100$ GB
of memory, respectively.

\section*{Acknowledgments}

This paper is the result of a collaboration with ChatGPT, which I
will refer to here as Astra. In early October 2026 I had Astra read
some 2,500 lines of notes I had written over the preceding seventeen
years on the problem of finding an involution of the kind presented
here. There followed, for many weeks, a back and forth which appeared
to lead nowhere. Eventually, Astra came up with the proposed involution
presented here.

It is impossible to say just how much my notes and suggestions
contributed to this, although Astra frequently referred to passages
in the notes in our discussions. Two things are clear, however:

I suggested trying to find an additional statistic which, together
with area and bounce, would uniquely determine a Dyck path of given
semilength. This idea had its origin in the observation that a
permutation is uniquely determined by its sets of descent tops and
descent bottoms, together with the right embracing numbers of its
letters. This was a crucial feature of the bijection at the heart
of \cite[Section~3]{CSZ} and was also used in the construction of
the bijection $\Psi$ in \cite[Section~5]{SW}.

And Astra came up with a candidate for such a statistic.

The proposed proof of the conjecture that the map described here is an
involution was developed entirely by ChatGPT and is being presented separately
in~\cite{Proof}.

I am also indebted to Bj\"orn Ragnar Bj\"ornsson for invaluable
computational support.

\end{document}